\documentclass[11pt,a4paper,dvipsnames,x11names]{amsart}
\usepackage[margin=30truemm]{geometry}
\IfFileExists{lmodern.sty}{\usepackage[T1]{fontenc}\usepackage{lmodern}}{}
\usepackage{amsmath,amsthm,amssymb,mathrsfs}
\usepackage{microtype}
\usepackage{graphicx}
\usepackage{tikz-cd}
\usetikzlibrary{positioning,arrows.meta,calc}
\tikzset{cells={font=\everymath\expandafter{\the\everymath\displaystyle}},}
\usepackage{aliascnt}
\usepackage{enumitem}
\usepackage{xcolor}
\usepackage[numbers]{natbib}

\renewcommand{\emph}[1]{\textcolor{blue}{\textit{#1}}}

\definecolor{CoralPink}{HTML}{C94B55}
\definecolor{DarkOrange}{HTML}{B85C00}
\usepackage{hyperref}
\hypersetup{
	pdftitle={Bridgeland stability conditions and derived base change},
	pdfauthor={Riku Fushimi},
	colorlinks=true,
	linkcolor=CoralPink, 
	filecolor=blue,
	urlcolor=DarkOrange,
	citecolor=DarkOrange
}
\usepackage{cleveref}

\crefname{thm}{Theorem}{Theorems}
\crefname{dfn}{Definition}{Definitions}
\crefname{prop}{Proposition}{Propositions}
\crefname{lem}{Lemma}{Lemmas}
\crefname{fct}{Fact}{Facts}
\crefname{rmk}{Remark}{Remarks}
\crefname{setup}{Setting}{Settings}
\crefname{section}{Section}{Sections}
\crefname{subsection}{Subsection}{Subsections}
\crefname{equation}{Equation}{Equations}
\crefname{main}{Theorem}{Theorems}

\newtheoremstyle{paper}{8pt plus 2pt minus 1pt}{8pt plus 2pt minus 1pt}{\normalfont}{0pt}{\bfseries}{.}{.5em}{\thmname{#1}\thmnumber{ #2}\thmnote{ \normalfont(#3)}}
\theoremstyle{paper}
\newtheorem{thm}{Theorem}[section]
\newtheorem{main}{Theorem}

\newaliascnt{dfn}{thm}
\newtheorem{dfn}[dfn]{Definition}
\aliascntresetthe{dfn}
\newaliascnt{prop}{thm}
\newtheorem{prop}[prop]{Proposition}
\aliascntresetthe{prop}
\newaliascnt{lem}{thm}
\newtheorem{lem}[lem]{Lemma}
\aliascntresetthe{lem}
\newaliascnt{fct}{thm}
\newtheorem{fct}[fct]{Fact}
\aliascntresetthe{fct}
\newaliascnt{rmk}{thm}
\newtheorem{rmk}[rmk]{Remark}
\aliascntresetthe{rmk}
\newaliascnt{setup}{thm}
\newtheorem{setup}[setup]{Setting}
\aliascntresetthe{setup}
\numberwithin{equation}{section}

\newcommand{\D}{\mathcal{D}}
\renewcommand{\H}{\mathcal H}
\renewcommand{\L}{\mathcal L}
\newcommand{\m}{\mathfrak m}
\newcommand{\T}{\mathcal T}
\newcommand{\U}{\mathcal U}
\newcommand{\V}{\mathcal V}

\newcommand{\RR}{\mathbf{R}}
\newcommand{\LL}{\mathbf{L}}

\newcommand{\CC}{\mathbb C}
\newcommand{\ZZ}{\mathbb{Z}}

\DeclareMathOperator{\Filt}{Filt}
\DeclareMathOperator{\Add}{Add}
\DeclareMathOperator{\id}{id}
\DeclareMathOperator{\colim}{colim}
\DeclareMathOperator{\coh}{coh}

\DeclareMathOperator{\Hom}{Hom}
\DeclareMathOperator{\End}{End}
\DeclareMathOperator{\EEnd}{\mathcal End}
\DeclareMathOperator{\RHom}{\RR Hom}
\DeclareMathOperator{\REnd}{\RR End}

\DeclareMathOperator{\thick}{thick}
\DeclareMathOperator{\SMC}{SMC}
\DeclareMathOperator{\SOD}{SOD}
\DeclareMathOperator{\preSMC}{preSMC}
\DeclareMathOperator*{\holim}{holim}
\DeclareMathOperator*{\hocolim}{hocolim}
\DeclareMathOperator{\fib}{fib}
\DeclareMathOperator{\cofib}{cofib}

\DeclareMathOperator{\Stab}{Stab}
\DeclareMathOperator{\Tstr}{Tstr}

\newcommand{\runin}[1]{\par\medskip\noindent\textit{#1.}\enspace}

\newcommand{\elementmap}[5]{{\renewcommand{\arraystretch}{1.15}\begin{array}{@{}c@{\quad}c@{\quad}c@{}}#1 & \xrightarrow{\quad#2\quad} & #3\\ \rotatebox[origin=c]{90}{$\in$} & & \rotatebox[origin=c]{90}{$\in$}\\ #4 & \mapstochar\xrightarrow{\hphantom{\quad#2\quad}} & #5\end{array}}}

\newcommand{\bracelist}[1]{\[\left\{\begin{minipage}{0.86\linewidth}\raggedright\begin{itemize}[nosep,leftmargin=1.4em]#1\end{itemize}\end{minipage}\right.\]}

\title[Bridgeland stability conditions and derived base change]{Bridgeland stability conditions\\ and derived base change}
\author{Riku Fushimi}
\address{Department of Mathematics, Nagoya University, Chikusa-ku, Nagoya 464-8602, Japan}
\email{fushimi.riku.h9@s.mail.nagoya-u.ac.jp}
\date{December 29, 2026}

\begin{document}

\begin{abstract}
We show that $t$-structures, semiorthogonal decompositions and Bridgeland stability conditions on suitable derived categories of a dg category over a commutative ring $R$ are in natural bijection with those after derived base change along a quotient map $R\to R/I$, although the categories themselves may change drastically. The bijections are induced by restriction of scalars. This has applications to both algebra and geometry. On the algebraic side, let $A$ be a module-finite algebra over a commutative noetherian local ring $R$, and let $I$ be a proper ideal of $R$. Then the $t$-structures, bounded or not, on the finite-length derived categories of $A$ and of $A\otimes^{\LL}_RR/I$ are in natural bijection, and the spaces of stability conditions on these categories are isometric. On the geometric side, the same holds for the derived categories of coherent sheaves on a separated noetherian scheme over $R$ and on its derived base change to $R/I$, with cohomology supported on the closed fiber.
\end{abstract}

\maketitle
\setcounter{tocdepth}{1}
\tableofcontents

\section{Introduction}\label{sec:intro}

\subsection{Background}\label{sec:intro-background}

Bridgeland stability conditions \cite{Bri} and $t$-structures \cite{BBD} are basic structures on a triangulated category $\T$. The space $\Stab(\T)$ of stability conditions on $\T$, taken with respect to a fixed finite rank quotient of $K_0(\T)$, is a complex manifold \cite{Bri}, and determining it, or even one of its connected components, is a difficult problem in general.

An important case is when $\T$ is the derived category of a scheme or an algebra over a commutative noetherian ring, with cohomology supported over a closed point of the base. For a Kleinian singularity, Bridgeland described a connected component of the space of stability conditions on the derived category of coherent sheaves on the minimal resolution supported on the exceptional fiber \cite{Bri09Kl}; by the McKay correspondence \cite{KV00,BKR01}, this category is equivalent to the finite-length derived category of the complete preprojective algebra of the corresponding extended Dynkin type. For type $A$, Ishii, Ueda and Uehara showed that this component is the whole space and that it is simply connected \cite{IUU10}. Other examples that have been studied include the local projective plane \cite{Bri06CY3} and three-dimensional Calabi--Yau fibrations \cite{Toda-CY}.

In several cases, stability conditions before and after passing to the closed fiber are known to correspond to each other, although the categories are different. For a smooth projective family over $\CC[[t]]$, Toda compared stability conditions on the derived category of coherent sheaves supported on the closed fiber with those on the derived category of the closed fiber itself \cite[Section~5]{Toda-CY}. Kawatani showed $\Stab\D^{\mathrm b}(\operatorname{mod}R)\cong\Stab\D^{\mathrm b}(\operatorname{mod}k)$ for an artinian local ring $R$ with residue field $k$, and the analogous statement for infinitesimal deformations of smooth projective curves \cite{Kaw26}. Enomoto \cite{Eno26} showed that derived base change of a connective dg algebra over a complete local ring to the residue field induces an isomorphism between spaces of algebraic stability conditions, using the reduction of silting objects \cite{Fus}, and applied this to maximal modifying algebras.

In this paper we prove a general theorem on derived base change of dg categories that extends these results for stability conditions with the support property. It also applies to all $t$-structures and semiorthogonal decompositions.

\subsection{Main results}\label{sec:intro-main}

Let $R\to S$ be a morphism of connective commutative dg rings such that $H^0(R)\to H^0(S)$ is surjective, and put $I=\ker(H^0(R)\to H^0(S))$; the main example is $S=R/I$ for an ideal $I$ of a commutative ring $R$. Let $\mathscr A$ be a small dg $R$-category, let $\mathscr D\subseteq\D(\mathscr A)$ be an essentially small thick subcategory, and let $\mathscr C$ be its inverse image under restriction of scalars $\iota$:
\[
	\begin{tikzcd}[row sep=1.2em]
		\D(\mathscr A\otimes^{\LL}_RS)\ar[r,"\iota"] & \D(\mathscr A)\\
		\mathscr C\ar[r,"\iota"]\ar[u,phantom,"\subseteq" sloped] & \mathscr D.\ar[u,phantom,"\subseteq" sloped]
	\end{tikzcd}
\]
In general, $\iota$ is neither full, nor faithful, nor essentially surjective. We assume:
\begin{itemize}
	\item[(A1)] for $M,N\in\mathscr D$, $\Hom(M,\Sigma^iN)=0$ for $i\ll0$;
	\item[(A2)] $\mathscr C$ is essentially small, and $\mathscr D=\Filt\iota\mathscr C$, where $\Filt$ denotes the extension closure.
\end{itemize}
Both hold if $\mathscr D$ admits a bounded $t$-structure and is generated by $\iota\mathscr C$ as a thick subcategory (\cref{rmk:A2}).

\begin{main}[\cref{thm:tstr}]\label{main:tstr}
	Restriction of scalars induces bijections
	\[
		\begin{array}{c@{\quad}c@{\quad}c}
			\{t\text{-structures on }\mathscr C\} & \xrightarrow{\ \sim\ } & \{t\text{-structures on }\mathscr D\}\\
			\rotatebox{90}{$\subseteq$} & & \rotatebox{90}{$\subseteq$}\\
			\{\text{bounded }t\text{-structures on }\mathscr C\} & \xrightarrow{\ \sim\ } & \{\text{bounded }t\text{-structures on }\mathscr D\}\\
			\rotatebox{90}{$\subseteq$} & & \rotatebox{90}{$\subseteq$}\\
			\{\text{algebraic }t\text{-structures on }\mathscr C\} & \xrightarrow{\ \sim\ } & \{\text{algebraic }t\text{-structures on }\mathscr D\}
		\end{array}
	\]
	given by $(\U,\V)\mapsto(\Filt\iota\U,\Filt\iota\V)$, with inverse $(\U,\V)\mapsto(\iota^{-1}\U,\iota^{-1}\V)$.
\end{main}

The proof that $(\iota^{-1}\U,\iota^{-1}\V)$ is a $t$-structure essentially follows Polishchuk's method of inducing $t$-structures through unbounded derived categories \cite[Section~2]{Pol-constant}, using Neeman's theorem on $t$-structures generated by sets of objects \cite{Nee21}. In the opposite direction, Macr\`i, Mehrotra and Stellari gave conditions on an exact functor under which the extension closure of the image of a heart is again the heart of a bounded $t$-structure \cite[Lemma~2.11]{MMS09}. In our setting, these conditions hold for every bounded $t$-structure on $\mathscr C$ by (A2) and \cref{prop:hom}. We show moreover that $\iota^{-1}$ and $\Filt\iota$ are mutually inverse, and that this holds for unbounded $t$-structures as well.

For a triangulated category $\T$, let $\SOD_n(\T)$ be the set of semiorthogonal decompositions $\T=\T_1\perp\cdots\perp\T_n$. Since stable $t$-structures are the same as semiorthogonal decompositions with two components, \cref{main:tstr} gives the following.

\begin{main}[\cref{thm:SOD}]\label{main:SOD}
	For every $n\ge1$ there is a bijection
	\[
		\elementmap{\SOD_n(\mathscr C)}{\sim}{\SOD_n(\mathscr D)}{\mathscr C_1\perp\cdots\perp\mathscr C_n}{\Filt\iota\mathscr C_1\perp\cdots\perp\Filt\iota\mathscr C_n,}
	\]
	whose inverse is given by $\mathscr D_1\perp\cdots\perp\mathscr D_n\mapsto\iota^{-1}\mathscr D_1\perp\cdots\perp\iota^{-1}\mathscr D_n$.
\end{main}

Kuznetsov constructed, under suitable assumptions, base change of semiorthogonal decompositions of $\D^{\mathrm b}(\coh X)$ that are linear over a base \cite{Kuz11}, and Belmans, Okawa and Ricolfi showed that, for smooth and proper families, semiorthogonal decompositions of a fiber extend uniquely to base-linear ones over its infinitesimal neighborhoods \cite[Section~7]{BOR}. As a step, they proved that $\Filt\iota$ sends semiorthogonal decompositions of $\D^{\mathrm b}(\coh X_0)$ to those of $\D^{\mathrm b}(\coh X_n)$, where $X_n$ is an infinitesimal neighborhood of the closed fiber $X_0$ and $\iota$ is the pushforward \cite[Proposition~7.3]{BOR}. \Cref{main:SOD} shows that this map is bijective, and it requires no smoothness, properness or linearity over the base. On the other hand, it concerns categories whose objects are annihilated by a power of $I$, rather than all of $\D^{\mathrm b}(\coh X)$ or $\operatorname{Perf}X$ for a family $X$.

For stability conditions, fix a surjection $v\colon K_0(\mathscr D)\to\Lambda$ onto a free abelian group of finite rank, and use $v\circ K_0(\iota)$ for $\mathscr C$.

\begin{main}[\cref{thm:stab}]\label{main:stab}
	There is an isometric biholomorphism
	\[
		\elementmap{\Stab_\Lambda(\mathscr C)}{\sim}{\Stab_\Lambda(\mathscr D)}{(Z,\mathcal P_{\mathscr C})}{(Z,\Filt\iota\mathcal P_{\mathscr C}),}
	\]
	whose inverse is given by $(Z,\mathcal P_{\mathscr D})\mapsto(Z,\iota^{-1}\mathcal P_{\mathscr D})$. Here $\Filt\iota$ and $\iota^{-1}$ are applied to $\mathcal P(\phi)$ for each phase $\phi$.
\end{main}

If $\mathscr D$ admits a bounded $t$-structure, in particular if $\Stab_\Lambda(\mathscr D)\neq\emptyset$, then $K_0(\iota)$ is an isomorphism (\cref{rmk:K0}), so \cref{main:stab} identifies $\Stab(\mathscr C)$ and $\Stab(\mathscr D)$ whenever $K_0(\mathscr D)$ is free of finite rank.

Stability conditions can be pulled back along suitable exact functors \cite[Corollary~2.2.2]{Pol-constant}, \cite[Section~2.2]{MMS09}, and Toda and Kawatani constructed their comparison maps in this way. Toda showed that, under a rationality assumption, his map restricts to a homeomorphism from a connected component onto a connected component of the space of stability conditions on the closed fiber whose central charges come from the family \cite[Theorem~5.5]{Toda-CY}. For algebraic stability conditions, a construction in the opposite direction is given in \cite[Proposition~2.12]{MMS09}. In the settings of Toda and Enomoto, the comparison maps were already shown to preserve the distance between slicings and the norms on central charges \cite[Lemma~5.3]{Toda-CY}, \cite[proof of Theorem~5.5]{Eno26}. \Cref{main:stab} shows that, in our setting, the pullback is always bijective and isometric for the generalized metric of \cite{Bri}, which also involves the masses of objects. Toda and Kawatani work with locally finite stability conditions, whereas we impose the support property.

\runin{Applications} The setting covers noetherian algebras and schemes (\cref{sec:noetherian}). Let $R$ be a commutative noetherian local ring and $I\subseteq R$ a proper ideal. For a module-finite $R$-algebra $A$, \cref{main:tstr,main:SOD,main:stab} apply to $\mathscr D=\D^{\mathrm b}_{\mathrm{fl}}(\operatorname{mod}A)$ and its inverse image $\mathscr C$ in $\D(A\otimes^{\LL}_RR/I)$, which is $\D^{\mathrm b}_{\mathrm{fl}}(\operatorname{mod}A/IA)$ if $A$ and $R/I$ are Tor-independent over $R$ (\cref{prop:ex-algebra}). When $A=R$ is artinian and $I$ is its maximal ideal, this recovers Kawatani's isomorphism \cite[Proposition~1.1]{Kaw26}. The general theorem also applies to the setting of Enomoto, where it extends his isomorphism \cite[Theorem~5.5]{Eno26} to all stability conditions (\cref{rmk:ex-dg}). For a separated noetherian scheme $X$ over $R$, the same holds for the derived categories of coherent sheaves supported on the closed fiber (\cref{prop:ex-scheme}). For flat families over $\CC[[t]]$ and over artinian local rings, this extends the comparisons of Toda \cite[Section~5]{Toda-CY} and Kawatani \cite[Theorem~1.2]{Kaw26}, respectively, for stability conditions with the support property.

As a further application, let $Y$ be a partial crepant resolution of an $A_n$ or $cA_n$ singularity whose closed fiber consists of $m$ curves, and consider the derived category of coherent sheaves on $Y$ supported on the closed fiber. Its $t$-structures, semiorthogonal decompositions and stability conditions correspond to those for the minimal resolution of the $A_m$ surface singularity. Hence, by \cite{IUU10}, its space of stability conditions is connected and simply connected if the base field is $\CC$ (\cref{thm:typeA}). For a crepant small resolution of an isolated $cA_n$ singularity whose general hyperplane section is the minimal resolution, this reduction to the surface case is due to Toda \cite[Theorem~7.2]{Toda-CY}.

\subsection{Organization}\label{sec:intro-organization}

In \cref{sec:prelim} we recall $t$-structures, simple-minded collections, semiorthogonal decompositions and Bridgeland stability conditions. In \cref{sec:basechange} we introduce the setting and prove the two basic tools: a criterion for lifting objects along $\iota$ (\cref{prop:lift}) and a comparison of Hom groups (\cref{prop:hom}). \Cref{sec:tstr} is devoted to $t$-structures, simple-minded collections and semiorthogonal decompositions, and contains the proofs of \cref{main:tstr,main:SOD}. In \cref{sec:stab} we prove \cref{main:stab}. In \cref{sec:examples} we apply the results to noetherian algebras and schemes, and to partial crepant resolutions of type $A$.

\subsection*{Conventions and notation}
We use cohomological grading, so that a dg ring $R$ is connective if $R^{>0}=0$, and write $\Sigma$ for the shift. Modules are right modules. For a small dg category $\mathscr A$, we write $\D(\mathscr A)$ for the derived category of right dg $\mathscr A$-modules. Subcategories are full and closed under isomorphisms, and a thick subcategory is a triangulated subcategory closed under direct summands. Unless stated otherwise, stability conditions are required to satisfy the support property.

\subsection*{Acknowledgements}
The author would like to express his sincere gratitude to his supervisor Akira Ishii for his continuous support and encouragement. The author is grateful to Shu Nimura for valuable comments at seminars, and to Kotaro Kawatani for discussions on the relation between this paper and his independent work on stability conditions under infinitesimal deformations of varieties. The author also thanks Issei Enomoto for exchanging drafts of our papers before his paper appeared.

\subsection*{Use of AI}
The author used OpenAI's GPT-6 and Anthropic's Claude Opus 5.5 and Claude Opus 5.6 in the research and in the preparation of this paper, including the development and revision of statements, proofs and exposition. The author has reviewed the resulting manuscript and takes full responsibility for its mathematical content.

\section{Preliminaries}\label{sec:prelim}

For a class $\mathcal X$ of objects of a triangulated category $\T$, we write $\Filt\mathcal X$ for the full subcategory of objects admitting a finite filtration with factors in $\mathcal X$, and, if $\T$ has coproducts, $\Add\mathcal X$ for the full subcategory of direct summands of coproducts of objects of $\mathcal X$. We write $\thick\mathcal X$ for the smallest thick subcategory containing $\mathcal X$. We put $\mathcal X^{\perp}=\{Y\in\T\mid\Hom_{\T}(\mathcal X,Y)=0\}$, and define ${}^{\perp}\mathcal X$ dually. For two classes $\mathcal X$ and $\mathcal Y$, we write $\mathcal X\ast\mathcal Y$ for the full subcategory of objects $E$ admitting a triangle $X\to E\to Y\to\Sigma X$ with $X\in\mathcal X$ and $Y\in\mathcal Y$.

\subsection{\texorpdfstring{$t$}{t}-structures}\label{sec:t-prelim}

A \emph{$t$-structure} \cite{BBD} on $\T$ is a pair $(\U,\V)$ of full subcategories closed under isomorphisms such that
\begin{itemize}
	\item[(i)] $\Sigma\U\subseteq\U$ and $\Sigma^{-1}\V\subseteq\V$;
	\item[(ii)] $\Hom_{\T}(\U,\V)=0$;
	\item[(iii)] $\T=\U\ast\V$.
\end{itemize}
Then $\V=\U^{\perp}$ and $\U={}^{\perp}\V$; we call $\U$ the \emph{aisle} and $\V$ the \emph{coaisle}. We put $\T^{\le n}=\Sigma^{-n}\U$ and $\T^{\ge n}=\Sigma^{1-n}\V$, and write $\tau^{\le n}$ and $\tau^{\ge n}$ for the truncation functors. The \emph{heart} $\T^{\le0}\cap\T^{\ge0}$ is an abelian category.

A $t$-structure is \emph{bounded} if $\T=\bigcup_n(\T^{\le n}\cap\T^{\ge-n})$; it is then determined by its heart \cite[Section~3]{Bri}. A bounded $t$-structure is \emph{algebraic} if its heart is a length category with finitely many isomorphism classes of simple objects. We write $\Tstr(\T)$ for the set of all $t$-structures on $\T$, not necessarily bounded or non-degenerate, and $\Tstr^{\mathrm b}(\T)\supseteq\Tstr^{\mathrm{alg}}(\T)$ for the subsets of bounded and of algebraic $t$-structures.

A finite set $\L$ of objects of $\T$ is a \emph{pre-simple-minded collection} if $\Hom_{\T}(\L,\Sigma^{<0}\L)=0$, the ring $\End_{\T}(L)$ is a division ring for every $L\in\L$, and $\Hom_{\T}(L,L')=0$ for distinct $L,L'\in\L$. It is a \emph{simple-minded collection} if moreover $\thick\L=\T$. We write $\preSMC(\T)\supseteq\SMC(\T)$ for the sets of pre-simple-minded and of simple-minded collections up to isomorphism.

\begin{fct}[{\cite{Al09,KoY14}}]\label{fct:SMC-alg}
	There is a bijection
	\[
		\elementmap{\SMC(\T)}{\sim}{\Tstr^{\mathrm{alg}}(\T)}{\L}{(\text{the $t$-structure with heart }\Filt\L),}
	\]
	whose inverse sends a $t$-structure to the set of simple objects of its heart.
\end{fct}

The finiteness assumptions in \cite{KoY14} are not needed for the proof.

A \emph{semiorthogonal decomposition} \cite{BK89} $\T=\T_1\perp\cdots\perp\T_n$ consists of thick subcategories $\T_i$ such that $\Hom_{\T}(\T_i,\T_j)=0$ for $i<j$ and $\T=\T_1\ast\cdots\ast\T_n$. We write $\SOD_n(\T)$ for the set of semiorthogonal decompositions of $\T$ with $n$ components. A $t$-structure $(\U,\V)$ is \emph{stable} \cite{Miy91} if $\Sigma^{-1}\U\subseteq\U$. Stable $t$-structures are the same as semiorthogonal decompositions $\T=\U\perp\V$.

\subsection{Bridgeland stability conditions}\label{sec:stab-prelim}

We recall stability conditions with the support property \cite{Bri,KS08,Bay}. In this subsection, $\T$ is an essentially small triangulated category, $v\colon K_0(\T)\to\Lambda$ is a surjective homomorphism onto a free abelian group of finite rank, and $\|\cdot\|$ is a norm on $\Lambda\otimes_{\ZZ}\mathbb R$.

\begin{dfn}\label{dfn:slicing}
	A \emph{slicing} of $\T$ is a family $\mathcal P=(\mathcal P(\phi))_{\phi\in\mathbb R}$ of full additive subcategories such that:
	\begin{itemize}
		\item[(i)] $\mathcal P(\phi+1)=\Sigma\mathcal P(\phi)$;
		\item[(ii)] $\Hom_{\T}(\mathcal P(\phi),\mathcal P(\psi))=0$ for $\phi>\psi$;
		\item[(iii)] every $0\neq E\in\T$ has a \emph{Harder--Narasimhan (HN) filtration}, that is, a sequence of triangles $E_{i-1}\to E_i\to A_i\to\Sigma E_{i-1}$ ($1\le i\le r$) with $E_0=0$, $E_r=E$ and $0\neq A_i\in\mathcal P(\phi_i)$ for $\phi_1>\cdots>\phi_r$.
	\end{itemize}
	For an interval $J\subseteq\mathbb R$, we write $\mathcal P(J)=\Filt\bigl(\bigcup_{\phi\in J}\mathcal P(\phi)\bigr)$.
\end{dfn}

The factors $A_i$ are unique up to isomorphism. We put $\phi^+_{\mathcal P}(E)=\phi_1$ and $\phi^-_{\mathcal P}(E)=\phi_r$.

\begin{dfn}\label{dfn:stab}
	A \emph{stability condition} on $\T$ (with respect to $v$) is a pair $\sigma=(Z,\mathcal P)$ consisting of
	\bracelist{
		\item a group homomorphism $Z\colon\Lambda\to\CC$, the \emph{central charge};
		\item a slicing $\mathcal P$ of $\T$,
	}
	such that, writing $Z(E)=Z(v(E))$:
	\begin{itemize}
		\item[(i)] $Z(E)\in\mathbb R_{>0}\,e^{i\pi\phi}$ for $0\neq E\in\mathcal P(\phi)$;
		\item[(ii)] (\emph{support property}) there is $C>0$ with
		\begin{equation}\label{eq:prelim-support}
			\|v(E)\|\le C\,|Z(E)|\qquad\text{for all }\phi\text{ and }0\neq E\in\mathcal P(\phi).
		\end{equation}
	\end{itemize}
	The nonzero objects of $\mathcal P(\phi)$ are called \emph{$\sigma$-semistable of phase $\phi$}. We write $\Stab_\Lambda(\T)$ for the set of stability conditions, and $\Stab(\T)$ if $\Lambda=K_0(\T)$ is free of finite rank and $v=\id$.
\end{dfn}

Stability conditions can also be described in terms of hearts. A \emph{stability function} on an abelian category $\mathcal H$ is a homomorphism $Z\colon K_0(\mathcal H)\to\CC$ with
\[
	Z(E)\in\{re^{i\pi\phi}\mid r>0,\ 0<\phi\le1\}\qquad(0\neq E\in\mathcal H).
\]
Writing $\phi(E)=\arg Z(E)/\pi$, an object $0\neq E\in\mathcal H$ is \emph{$Z$-semistable} if $\phi(F)\le\phi(E)$ for every nonzero subobject $F\subseteq E$. The stability function has the \emph{HN property} if every nonzero object has a finite filtration with semistable factors of strictly decreasing phases. Every stability function on a length category has the HN property \cite[Proposition~2.4]{Bri}.

Let $\mathrm{HZ}_\Lambda(\T)$ be the set of pairs $(\mathcal H,Z)$, where $\mathcal H$ is the heart of a bounded $t$-structure on $\T$ and $Z\colon\Lambda\to\CC$ is a homomorphism, such that $Z\circ v|_{K_0(\mathcal H)}$ is a stability function on $\mathcal H$ with the HN property and the inequality in \eqref{eq:prelim-support} holds, for some $C>0$, for all $Z$-semistable objects $E$ of $\mathcal H$.

\begin{fct}[{\cite[Proposition~5.3]{Bri}}]\label{fct:heart-stab}
	There is a bijection
	\[
		\elementmap{\Stab_\Lambda(\T)}{\sim}{\mathrm{HZ}_\Lambda(\T)}{(Z,\mathcal P)}{(\mathcal P((0,1]),Z).}
	\]
\end{fct}

The topology of $\Stab_\Lambda(\T)$ is induced by a generalized metric $d$ \cite[Proposition~8.1]{Bri}, defined as follows. For $\sigma=(Z,\mathcal P)$ and $0\neq E\in\T$ with HN factors $A_1,\ldots,A_r$, the \emph{mass} of $E$ is $m_\sigma(E)=\sum_i|Z(A_i)|$, and we put $m_\sigma(0)=0$. It satisfies the \emph{triangle inequality} $m_\sigma(Y)\le m_\sigma(X)+m_\sigma(W)$ for every triangle $X\to Y\to W\to\Sigma X$; this is \cite[Proposition~3.3]{Ike}, and a gap in the proof is filled in \cite[Lemma~5.2]{HLR26}. Both papers consider linear categories over a field, but the linearity is not used in the proof. For $\sigma,\tau\in\Stab_\Lambda(\T)$ put
\[
	d(\sigma,\tau)=\sup_{0\neq E\in\T}\max\left\{|\phi^+_\sigma(E)-\phi^+_\tau(E)|,\ |\phi^-_\sigma(E)-\phi^-_\tau(E)|,\ \left|\log\frac{m_\sigma(E)}{m_\tau(E)}\right|\right\}\in[0,\infty].
\]

\begin{fct}[{\cite[Theorem~1.2]{Bri}, \cite{Bay}}]\label{fct:deformation}
	The map $\Stab_\Lambda(\T)\to\Hom_{\ZZ}(\Lambda,\CC)$, $(Z,\mathcal P)\mapsto Z$, is a local homeomorphism. In particular, $\Stab_\Lambda(\T)$ is a complex manifold of dimension $\operatorname{rank}\Lambda$.
\end{fct}

\section{Derived base change}\label{sec:basechange}

\subsection{Setting}\label{sec:setting}

\begin{setup}\label{setup:RS}
	We fix a morphism $R\to S$ of connective commutative dg rings such that $H^0(R)\to H^0(S)$ is surjective, and put
	\[
		I=\ker\bigl(H^0(R)\to H^0(S)\bigr).
	\]
\end{setup}

\begin{setup}\label{setup:CD}
	In addition to \cref{setup:RS}, we fix a small dg $R$-category $\mathscr A$. Let $\mathscr A\otimes^{\LL}_RS$ be its derived base change, that is, $\mathscr A\otimes_RS'$, where $S'\to S$ is a quasi-isomorphism of dg $R$-algebras and $S'$ is K-flat over $R$. Let
	\[
		\iota\colon\D(\mathscr A\otimes^{\LL}_RS)\longrightarrow\D(\mathscr A)
	\]
	be the restriction of scalars along $\mathscr A\to\mathscr A\otimes_RS'$, $f\mapsto f\otimes1$. The functor $\iota$ is conservative. We fix an essentially small thick subcategory $\mathscr D\subseteq\D(\mathscr A)$ and put
	\[
		\mathscr C=\iota^{-1}(\mathscr D)=\{X\in\D(\mathscr A\otimes^{\LL}_RS)\mid\iota X\in\mathscr D\}.
	\]
	Thus we have a commutative diagram
	\[
		\begin{tikzcd}[row sep=1.2em]
			\D(\mathscr A\otimes^{\LL}_RS)\ar[r,"\iota"] & \D(\mathscr A)\\
			\mathscr C\ar[r,"\iota"]\ar[u,phantom,"\subseteq" sloped] & \mathscr D.\ar[u,phantom,"\subseteq" sloped]
		\end{tikzcd}
	\]
	We assume:
	\begin{itemize}
		\item[(A1)] for $M,N\in\mathscr D$, $\Hom_{\D(\mathscr A)}(M,\Sigma^iN)=0$ for $i\ll0$;
		\item[(A2)] $\mathscr C$ is essentially small, and $\mathscr D=\Filt\iota\mathscr C$.
	\end{itemize}
\end{setup}

\subsection{A quasi-free resolution}\label{sec:QS}

The resolution of $S$ constructed below is a noncommutative version of Tate's construction \cite{Tat57}. For a set $J$ and $n\ge1$, the dg $R$-module $(\Sigma^nR)^{(J)}$ is free on generators $e_j$ ($j\in J$) of degree $-n$. For a graded $R$-module $V$, we write $T_RV$ for the tensor algebra of $V$ over $R$.

\begin{lem}\label{lem:resolution}
	There are sets $J_n$ ($n\ge1$) and a differential $d_{QS}$ on $T_RV$, where
	\[
		V=\bigoplus_{n\ge1}(\Sigma^nR)^{(J_n)},
	\]
	making $T_RV$ a dg $R$-algebra, together with a quasi-isomorphism of dg $R$-algebras
	\[
		QS=(T_RV,d_{QS})\xrightarrow{\ \simeq\ }S.
	\]
\end{lem}
\begin{proof}
	For $n\ge1$ put $V_n=(\Sigma^nR)^{(J_n)}$ and $V_{\le n}=\bigoplus_{1\le m\le n}V_m$, and put $F_n=T_R(V_{\le n})$; thus $F_0=R$. By induction on $n\ge0$ we construct the sets $J_n$, a differential $d_{QS}$ on $F_n$ extending that of $F_{n-1}$, and a morphism $\varphi_n\colon F_n\to S$ of dg $R$-algebras extending $\varphi_{n-1}$, such that:
	\begin{itemize}
		\item[(a)$_n$] $H^i(\varphi_n)\colon H^i(F_n)\to H^i(S)$ is bijective for $i>-n$;
		\item[(b)$_n$] $H^{-n}(\varphi_n)$ is surjective.
	\end{itemize}
	For $n=0$, let $\varphi_0$ be the structure map; (b)$_0$ is the surjectivity of $H^0(R)\to H^0(S)$.

	Let $n\ge1$, and let
	\[
		K=\ker\bigl(H^{-n+1}(F_{n-1})\to H^{-n+1}(S)\bigr);
	\]
	for $n=1$ this is $I$. Choose
	\begin{itemize}
		\item cocycles $z_j\in F_{n-1}^{-n+1}$ ($j\in J'_n$) whose classes generate $K$ as an $H^0(R)$-module, and $s_j\in S^{-n}$ with $d_Ss_j=\varphi_{n-1}(z_j)$;
		\item cocycles $t_l\in S^{-n}$ ($l\in J''_n$) whose classes generate $H^{-n}(S)$ as an $H^0(R)$-module.
	\end{itemize}
	Put $J_n=J'_n\sqcup J''_n$, and extend $d_{QS}$ and $\varphi_{n-1}$ to $F_n$ by
	\[
		\begin{aligned}
			d_{QS}(e_j)&=z_j, & \varphi_n(e_j)&=s_j & &(j\in J'_n),\\
			d_{QS}(e_l)&=0, & \varphi_n(e_l)&=t_l & &(l\in J''_n).
		\end{aligned}
	\]
	Since $F_{n-1}$ and $F_n$ agree in degrees $>-n$ and $F_n^{-n}=F_{n-1}^{-n}\oplus\bigoplus_{j\in J_n}R^0e_j$, we have $H^i(F_n)=H^i(F_{n-1})$ for $i>-n+1$ and $H^{-n+1}(F_n)=H^{-n+1}(F_{n-1})/K$. Hence (a)$_n$ follows from (a)$_{n-1}$ and (b)$_{n-1}$, and (b)$_n$ holds by the choice of the $t_l$.

	Finally, put $QS=\bigcup_nF_n=T_RV$. Since $H^i(QS)=\colim_nH^i(F_n)$, the union of the $\varphi_n$ is a quasi-isomorphism by (a)$_n$.
\end{proof}

We assign weight $n$ to each generator of degree $-n$, and to a word the sum of the weights of its letters. Since $R$ is connective, the differential of a generator is an $R$-linear combination of words of strictly smaller weight. Hence the filtration of $QS=T_RV$ by weight shows that $QS$ is semifree, and in particular K-flat, as a dg $R$-module. We may therefore take $S'=QS$ in \cref{setup:CD}, and from now on we use this model:
\[
	\D(\mathscr A\otimes^{\LL}_RS)=\D(\mathscr A\otimes_RQS).
\]

\subsection{Lifting objects and comparing Hom groups}\label{sec:lift-hom}

\begin{prop}\label{prop:lift}
	Let $M\in\D(\mathscr A)$ satisfy
	\[
		\tau^{<0}\REnd_{\mathscr A}(M)=0,\qquad I\cdot\id_M=0\ \text{in}\ \End_{\D(\mathscr A)}(M).
	\]
	Then there is $\widetilde M\in\D(\mathscr A\otimes^{\LL}_RS)$ with $\iota\widetilde M\cong M$.
\end{prop}
\begin{proof}
	We may assume that $M$ is K-projective; then $H^i(\EEnd_{\mathscr A}(M))=\Hom_{\D(\mathscr A)}(M,\Sigma^iM)$. A right $\mathscr A\otimes_RQS$-module structure on $M$ extending its $\mathscr A$-module structure is the same as a morphism of dg $R$-algebras $QS\to\EEnd_{\mathscr A}(M)^{\mathrm{op}}$, so it suffices to construct such a morphism. With $F_n=T_R(V_{\le n})$ as in the proof of \cref{lem:resolution}, we construct morphisms of dg $R$-algebras $\varphi_n\colon F_n\to\EEnd_{\mathscr A}(M)^{\mathrm{op}}$, each extending the previous one, by induction on $n$. For $n=0$, let $\varphi_0$ be given by the $R$-action on $M$.

	Let $n\ge1$ and let $e$ be a generator of degree $-n$. Then $\varphi_{n-1}(d_{QS}e)$ is a cocycle of degree $-n+1$, and it is a coboundary:
	\begin{itemize}
		\item for $n=1$, $d_{QS}e\in R^0$ represents an element of $I$, and $\varphi_0(d_{QS}e)$ represents its action on $M$, which is zero by $I\cdot\id_M=0$;
		\item for $n\ge2$, we have $H^{-n+1}(\EEnd_{\mathscr A}(M))=0$ by assumption.
	\end{itemize}
	Choose $h_e\in\EEnd_{\mathscr A}(M)^{-n}$ whose differential is $\varphi_{n-1}(d_{QS}e)$, and extend $\varphi_{n-1}$ to $F_n$ by $\varphi_n(e)=h_e$. The union of the $\varphi_n$ is the desired morphism.
\end{proof}

\begin{dfn}\label{dfn:LOmega}
	Following \cite[Definition~1.9]{Pri20}, we put
	\[
		\LL\Omega^1_{S/R}=\fib\bigl(S\otimes^{\LL}_RS\xrightarrow{\ \mu\ }S\bigr)\in\D(S\otimes^{\LL}_RS^{\mathrm{op}}),
	\]
	where $\mu$ is the multiplication, regarded as a morphism of dg $S$-bimodules.
\end{dfn}

\begin{lem}\label{lem:LOmega-filtration}
	There is a sequence $0=\LL\Omega^1_{\le0}\to\LL\Omega^1_{\le1}\to\LL\Omega^1_{\le2}\to\cdots$ in $\D(S\otimes^{\LL}_RS^{\mathrm{op}})$ such that:
	\begin{itemize}
		\item[(1)] $\LL\Omega^1_{S/R}\cong\hocolim_n\LL\Omega^1_{\le n}$;
		\item[(2)] $\cofib\bigl(\LL\Omega^1_{\le n-1}\to\LL\Omega^1_{\le n}\bigr)\in\Add\Sigma^n(S\otimes^{\LL}_RS^{\mathrm{op}})$ for every $n\ge1$.
	\end{itemize}
\end{lem}
\begin{proof}
	By \cref{lem:resolution} we may replace $S$ by $QS=(T_RV,d_{QS})$. Since $\mu\colon QS\otimes_RQS\to QS$ is surjective, $\LL\Omega^1_{S/R}$ is represented by the bimodule of noncommutative K\"ahler differentials
	\[
		\Omega^1_{QS/R}=\ker\bigl(QS\otimes_RQS\xrightarrow{\ \mu\ }QS\bigr).
	\]
	For $x\in QS$ put $\delta(x)=x\otimes1-1\otimes x$. As a graded $QS$-bimodule, $\Omega^1_{QS/R}$ is free on the elements $\delta(e)$, where $e$ runs over the generators of $V$ (see e.g.\ \cite{CQ95}). Let $\Omega^1_{\le n}$ be the sub-bimodule generated by the $\delta(e)$ with $\deg e\ge-n$. If $\deg e=-n$, then $d_{QS}e$ is a noncommutative polynomial in generators of degree $>-n$. Since $\delta$ is a derivation commuting with the differentials, it follows that $\Omega^1_{\le n}$ is a dg sub-bimodule and
	\[
		\Omega^1_{\le n}/\Omega^1_{\le n-1}\cong\bigl(\Sigma^n(QS\otimes_RQS^{\mathrm{op}})\bigr)^{(J_n)}.
	\]
	Since $\Omega^1_{QS/R}=\bigcup_n\Omega^1_{\le n}$, we may take $\LL\Omega^1_{\le n}=\Omega^1_{\le n}$.
\end{proof}

\begin{prop}[{cf.\ \cite[Lemma~4.7]{Fus}}]\label{prop:hom}
	Let $X,Y\in\D(\mathscr A\otimes^{\LL}_RS)$, and assume that $\Hom_{\D(\mathscr A)}(\iota X,\Sigma^i\iota Y)=0$ for $i\ll0$. Let $k\in\ZZ$. Then $\Hom(X,\Sigma^iY)=0$ for all $i<k$ if and only if $\Hom_{\D(\mathscr A)}(\iota X,\Sigma^i\iota Y)=0$ for all $i<k$. In this case, $\iota$ induces an isomorphism
	\[
		\Hom(X,\Sigma^kY)\xrightarrow{\ \sim\ }\Hom_{\D(\mathscr A)}(\iota X,\Sigma^k\iota Y).
	\]
\end{prop}
\begin{proof}
	Replacing $Y$ by $\Sigma^kY$, we may assume $k=0$. It suffices to show that if $\tau^{<0}\RHom_{\mathscr A}(\iota X,\iota Y)=0$, then $\iota$ induces an isomorphism
	\begin{equation}\tag{$\ast$}\label{eq:hom-ast}
		\tau^{\le0}\RHom(X,Y)\xrightarrow{\ \sim\ }\tau^{\le0}\RHom(\iota X\otimes^{\LL}_RS,Y)\simeq\tau^{\le0}\RHom_{\mathscr A}(\iota X,\iota Y).
	\end{equation}
	The ``if'' part is then clear. For the ``only if'' part, suppose that $\Hom_{\D(\mathscr A)}(\iota X,\Sigma^i\iota Y)\neq0$ for some $i<0$, and take the smallest such $i$; then \eqref{eq:hom-ast} for $\Sigma^iY$ gives $\Hom(X,\Sigma^iY)\neq0$.

	Applying $X\otimes^{\LL}_S-$ to the triangle $\LL\Omega^1_{S/R}\to S\otimes^{\LL}_RS\xrightarrow{\mu}S\to$ and using $X\otimes^{\LL}_S(S\otimes^{\LL}_RS)\cong\iota X\otimes^{\LL}_RS$, we obtain a triangle
	\[
		X\otimes^{\LL}_S\LL\Omega^1_{S/R}\longrightarrow\iota X\otimes^{\LL}_RS\longrightarrow X\longrightarrow
	\]
	whose second map is the counit. By \cref{lem:LOmega-filtration}, $X\otimes^{\LL}_S\LL\Omega^1_{S/R}\cong\hocolim_nX\otimes^{\LL}_S\LL\Omega^1_{\le n}$ with
	\[
		X\otimes^{\LL}_S\LL\Omega^1_{\le n}\in\Filt\Add\{\Sigma^m(\iota X\otimes^{\LL}_RS)\mid1\le m\le n\}.
	\]
	For $m\ge1$ we have $\RHom(\Sigma^m(\iota X\otimes^{\LL}_RS),Y)\cong\Sigma^{-m}\RHom_{\mathscr A}(\iota X,\iota Y)\in\D(R)^{>0}$. Hence
	\[
		\RHom(X\otimes^{\LL}_S\LL\Omega^1_{S/R},Y)\cong\holim_n\RHom(X\otimes^{\LL}_S\LL\Omega^1_{\le n},Y)\in\D(R)^{>0},
	\]
	which proves \eqref{eq:hom-ast}.
\end{proof}

\begin{rmk}\label{rmk:hom-automatic}
	By (A1), the vanishing condition for $i\ll0$ in \cref{prop:hom} is automatic for $X,Y\in\mathscr C$.
\end{rmk}

\section{\texorpdfstring{$t$}{t}-structures under derived base change}\label{sec:tstr}

We keep \cref{setup:CD}. In this section we prove the following.

\begin{thm}\label{thm:tstr}
	The following hold.
	\begin{itemize}
		\item[(1)] There is a bijection
		\[
			\elementmap{\Tstr(\mathscr C)}{\sim}{\Tstr(\mathscr D)}{(\U_{\mathscr C},\V_{\mathscr C})}{(\U_{\mathscr D},\V_{\mathscr D})}
		\]
		given by $\U_{\mathscr D}=\Filt\iota\U_{\mathscr C}$ and $\V_{\mathscr D}=\Filt\iota\V_{\mathscr C}$, whose inverse is given by $\U_{\mathscr C}=\iota^{-1}\U_{\mathscr D}$ and $\V_{\mathscr C}=\iota^{-1}\V_{\mathscr D}$.
		\item[(2)] The bijection (1) restricts to $\Tstr^{\mathrm b}(\mathscr C)\xrightarrow{\sim}\Tstr^{\mathrm b}(\mathscr D)$. For corresponding bounded $t$-structures with hearts $\H_{\mathscr C}$ and $\H_{\mathscr D}$, $\iota$ restricts to an exact fully faithful functor $\H_{\mathscr C}\to\H_{\mathscr D}$, and
		\[
			\iota\H_{\mathscr C}=\{M\in\H_{\mathscr D}\mid I\cdot\id_M=0\},\qquad\H_{\mathscr D}=\Filt\iota\H_{\mathscr C}.
		\]
		\item[(3)] The bijection (1) restricts to $\Tstr^{\mathrm{alg}}(\mathscr C)\xrightarrow{\sim}\Tstr^{\mathrm{alg}}(\mathscr D)$.
	\end{itemize}
\end{thm}

\subsection{Restriction of \texorpdfstring{$t$}{t}-structures}\label{sec:t-restriction}

In this subsection we show that $(\U_{\mathscr D},\V_{\mathscr D})\mapsto(\iota^{-1}\U_{\mathscr D},\iota^{-1}\V_{\mathscr D})$ is well defined. Following Polishchuk \cite[Section~2]{Pol-constant}, we extend the $t$-structure to the unbounded derived category $\D(\mathscr A)$, lift it to $\D(\mathscr A\otimes^{\LL}_RS)$, and then restrict it to $\mathscr C$.

\begin{fct}[{\cite[Theorem~2.3]{Nee21}}]\label{fct:Neeman}
	Let $\T$ be a well generated triangulated category, for example the derived category of a small dg category, and let $\mathcal S\subseteq\T$ be an essentially small full subcategory with $\Sigma\mathcal S\subseteq\mathcal S$. Let $\overline{\mathcal S}$ be the smallest full subcategory of $\T$ containing $\mathcal S$ and closed under extensions and coproducts. Then $(\overline{\mathcal S},\mathcal S^{\perp})$ is a $t$-structure on $\T$.
\end{fct}

Let $(\U_{\mathscr D},\V_{\mathscr D})\in\Tstr(\mathscr D)$. Applying \cref{fct:Neeman} to $\U_{\mathscr D}$ and to $\U_{\mathscr D}\otimes^{\LL}_RS=\{M\otimes^{\LL}_RS\mid M\in\U_{\mathscr D}\}$, we obtain $t$-structures
\[
	(\widetilde\U_{\mathscr D},\widetilde\V_{\mathscr D})\ \text{on}\ \D(\mathscr A),\qquad(\widetilde\U_{\mathscr C},\widetilde\V_{\mathscr C})\ \text{on}\ \D(\mathscr A\otimes^{\LL}_RS)
\]
with $\widetilde\V_{\mathscr D}=\U_{\mathscr D}^{\perp}$ and $\widetilde\V_{\mathscr C}=(\U_{\mathscr D}\otimes^{\LL}_RS)^{\perp}$. Since $\U_{\mathscr D}\subseteq\widetilde\U_{\mathscr D}$ and $\V_{\mathscr D}\subseteq\widetilde\V_{\mathscr D}$, the inclusion $\mathscr D\subseteq\D(\mathscr A)$ is $t$-exact.

\begin{lem}\label{lem:t-big}
	The functor $\iota\colon\D(\mathscr A\otimes^{\LL}_RS)\to\D(\mathscr A)$ is $t$-exact with respect to these $t$-structures. Moreover, $\iota^{-1}\widetilde\U_{\mathscr D}=\widetilde\U_{\mathscr C}$ and $\iota^{-1}\widetilde\V_{\mathscr D}=\widetilde\V_{\mathscr C}$.
\end{lem}
\begin{proof}
	Since $\Hom(M\otimes^{\LL}_RS,Y)\cong\Hom(M,\iota Y)$ for $M\in\U_{\mathscr D}$, we have $\iota\widetilde\V_{\mathscr C}\subseteq\widetilde\V_{\mathscr D}$. Since $\iota$ preserves extensions and coproducts, for $\iota\widetilde\U_{\mathscr C}\subseteq\widetilde\U_{\mathscr D}$ it suffices to show that $\iota(M\otimes^{\LL}_RS)=M\otimes_RQS$ lies in $\widetilde\U_{\mathscr D}$ for $M\in\U_{\mathscr D}$. This holds because the successive quotients of the weight filtration of $QS$ (\cref{sec:QS}) are coproducts of $\Sigma^pR$ with $p\ge0$, and $\widetilde\U_{\mathscr D}$ is closed under sequential homotopy colimits. Since $\iota$ is moreover conservative, the two equalities follow.
\end{proof}

\begin{prop}\label{prop:t-restriction}
	For $(\U_{\mathscr D},\V_{\mathscr D})\in\Tstr(\mathscr D)$, we have $(\iota^{-1}\U_{\mathscr D},\iota^{-1}\V_{\mathscr D})\in\Tstr(\mathscr C)$.
\end{prop}
\begin{proof}
	By \cref{lem:t-big} and the $t$-exactness of $\mathscr D\subseteq\D(\mathscr A)$, we have $\iota^{-1}\U_{\mathscr D}=\mathscr C\cap\widetilde\U_{\mathscr C}$ and $\iota^{-1}\V_{\mathscr D}=\mathscr C\cap\widetilde\V_{\mathscr C}$. So it suffices to show that $\mathscr C$ is closed under the truncations of $(\widetilde\U_{\mathscr C},\widetilde\V_{\mathscr C})$. Let $X\in\mathscr C$, and let $U\to X\to V\to\Sigma U$ be its truncation triangle. Since $\iota$ is $t$-exact, $\iota U\to\iota X\to\iota V\to\Sigma\iota U$ is the truncation triangle of $\iota X$ in $\D(\mathscr A)$. Since $\iota X\in\mathscr D$ and $\mathscr D\subseteq\D(\mathscr A)$ is $t$-exact, we have $\iota U,\iota V\in\mathscr D$, and hence $U,V\in\mathscr C$.
\end{proof}

Clearly, if $(\U_{\mathscr D},\V_{\mathscr D})$ is bounded, then so is $(\iota^{-1}\U_{\mathscr D},\iota^{-1}\V_{\mathscr D})$.

\subsection{Proof of \texorpdfstring{\cref{thm:tstr}(1) and (2)}{Theorem 4.1(1) and (2)}}\label{sec:t-proof}

\begin{proof}[Proof of \cref{thm:tstr}(1) and (2)]
	(1): Let $(\U_{\mathscr C},\V_{\mathscr C})\in\Tstr(\mathscr C)$. By \cref{prop:t-restriction}, it suffices to show that $(\Filt\iota\U_{\mathscr C},\Filt\iota\V_{\mathscr C})\in\Tstr(\mathscr D)$. Indeed, we have $\U_{\mathscr C}\subseteq\iota^{-1}(\Filt\iota\U_{\mathscr C})$ and $\Filt\iota(\iota^{-1}\U_{\mathscr D})\subseteq\U_{\mathscr D}$, and similarly for the coaisles. Since two $t$-structures coincide if the aisle and the coaisle of one are contained in those of the other, the two maps are then mutually inverse.

	We first show that this pair is a $t$-structure on the triangulated subcategory $\Filt\iota\mathscr C$ of $\mathscr D$. Let $U\in\U_{\mathscr C}$ and $V\in\V_{\mathscr C}$. Since $\Hom(U,\Sigma^iV)=0$ for $i\le0$, \cref{prop:hom,rmk:hom-automatic} give $\Hom(\iota U,\Sigma^i\iota V)=0$ for $i\le0$ and $\Hom(U,\Sigma V)\cong\Hom(\iota U,\Sigma\iota V)$. The former implies the Hom-vanishing by d\'evissage. By the latter, every extension of $\iota U$ by $\iota V$ is of the form $\iota Y$ for an extension $Y$ of $U$ by $V$ in $\mathscr C$. Truncating $Y$, we see that
	\[
		\iota\V_{\mathscr C}\ast\iota\U_{\mathscr C}\subseteq\iota\U_{\mathscr C}\ast\iota\V_{\mathscr C}.
	\]
	Decomposing the factors of a filtration by the $t$-structure on $\mathscr C$ and reordering them in this way, we obtain $\Filt\iota\mathscr C=\Filt\iota\U_{\mathscr C}\ast\Filt\iota\V_{\mathscr C}$. Finally, $\Filt\iota\mathscr C=\mathscr D$ by (A2).

	(2): As noted after \cref{prop:t-restriction}, the map $\iota^{-1}$ preserves boundedness. So does $\Filt\iota$, since the objects of $\iota\mathscr C$ are bounded and bounded objects are closed under extensions. Since $\iota$ is $t$-exact, it restricts to an exact functor $\H_{\mathscr C}\to\H_{\mathscr D}$, which is fully faithful by \cref{prop:hom}.

	We next determine its image. Clearly $I\cdot\id_M=0$ for every $M\in\iota\H_{\mathscr C}$. Conversely, let $M\in\H_{\mathscr D}$ with $I\cdot\id_M=0$. Since $\tau^{<0}\REnd(M)=0$, \cref{prop:lift} gives $\widetilde M\in\D(\mathscr A\otimes^{\LL}_RS)$ with $\iota\widetilde M\cong M$, and then $\widetilde M\in\iota^{-1}\H_{\mathscr D}=\H_{\mathscr C}$.

	It remains to show that $\H_{\mathscr D}=\Filt\iota\H_{\mathscr C}$. By the above description, $\iota\H_{\mathscr C}$ is closed under subobjects and quotients in $\H_{\mathscr D}$, and hence so is $\Filt\iota\H_{\mathscr C}$. Every object of $\mathscr D=\Filt\iota\mathscr C$ has a finite filtration with factors in shifts of $\iota\H_{\mathscr C}$. By induction on the length of such a filtration, the long exact sequence of the cohomology functor $H^0\colon\mathscr D\to\H_{\mathscr D}$ shows that $H^0(X)\in\Filt\iota\H_{\mathscr C}$ for every $X\in\mathscr D$. Taking $X\in\H_{\mathscr D}$ gives the claim.
\end{proof}

\begin{rmk}\label{rmk:A2}
	Assume that $\thick\iota\mathscr C=\mathscr D$ and that $\mathscr D$ admits a bounded $t$-structure. Then (A1) and (A2) hold. Indeed, (A1) is clear. For (A2), note that (A2) is used neither in \cref{prop:t-restriction} nor in the construction of the $t$-structure on $\Filt\iota\mathscr C$ in the proof of \cref{thm:tstr}(1).
	\begin{itemize}
		\item By \cref{prop:t-restriction}, the bounded $t$-structure on $\mathscr D$ induces one on $\mathscr C$, and by \cref{prop:hom}, $\iota$ identifies the heart on $\mathscr C$ with a full subcategory of the heart on $\mathscr D$. Hence the heart on $\mathscr C$ is essentially small, and so is $\mathscr C$, since its objects are obtained from shifts of objects of the heart by finitely many extensions.
		\item By that construction, $\Filt\iota\mathscr C$ admits a bounded $t$-structure. Hence it is idempotent complete \cite{LeChen}, and therefore thick in $\mathscr D$, so $\Filt\iota\mathscr C=\mathscr D$.
	\end{itemize}
\end{rmk}

\subsection{Simple-minded collections}\label{sec:SMC}

We deduce \cref{thm:tstr}(3) from the following theorem.

\begin{thm}\label{thm:SMC}
	There is a bijection
	\[
		\elementmap{\preSMC(\mathscr C)}{\sim}{\preSMC(\mathscr D)}{\L}{\iota\L,}
	\]
	which restricts to $\SMC(\mathscr C)\xrightarrow{\sim}\SMC(\mathscr D)$.
\end{thm}
\begin{proof}
	Since $\mathscr D=\Filt\iota\mathscr C$, every $M\in\mathscr D$ satisfies $I^N\cdot\id_M=0$ for $N\gg0$. Hence $I\cdot\id_M=0$ if $\End(M)$ is a division ring. The claim on pre-simple-minded collections now follows from \cref{prop:lift,prop:hom}.

	If $\L\in\SMC(\mathscr C)$, then $\thick\iota\L\supseteq\iota\mathscr C$, so $\iota\L\in\SMC(\mathscr D)$ by (A2). Conversely, assume $\iota\L\in\SMC(\mathscr D)$. By \cref{fct:SMC-alg}, $\iota\L$ is the set of simple objects of the heart $\H_{\mathscr D}=\Filt\iota\L$. Let $\H_{\mathscr C}$ be the corresponding heart of $\mathscr C$. By \cref{thm:tstr}(2), $\iota\H_{\mathscr C}\subseteq\H_{\mathscr D}$ is closed under subobjects and quotients and contains $\iota\L$, so every object of $\H_{\mathscr C}$ has a finite filtration with factors in $\L$. Hence $\thick\L\supseteq\thick\H_{\mathscr C}=\mathscr C$, and $\L\in\SMC(\mathscr C)$.
\end{proof}

\begin{proof}[Proof of \cref{thm:tstr}(3)]
	By \cref{fct:SMC-alg} and \cref{thm:SMC}, it suffices to show that for $\L\in\SMC(\mathscr C)$ the bounded $t$-structures with hearts $\Filt\L$ and $\Filt\iota\L$ correspond to each other under the bijection (1). Let $\H_{\mathscr D}$ be the heart corresponding to $\Filt\L$. Then $\Filt\iota\L\subseteq\H_{\mathscr D}$ by (2). Since both are hearts of bounded $t$-structures on $\mathscr D$, they coincide.
\end{proof}

\subsection{Semiorthogonal decompositions}\label{sec:SOD}

\begin{thm}\label{thm:SOD}
	For every $n\ge1$ there is a bijection
	\[
		\elementmap{\SOD_n(\mathscr C)}{\sim}{\SOD_n(\mathscr D)}{\mathscr C_1\perp\cdots\perp\mathscr C_n}{\mathscr D_1\perp\cdots\perp\mathscr D_n}
	\]
	given by $\mathscr D_i=\Filt\iota\mathscr C_i$, whose inverse is given by $\mathscr C_i=\iota^{-1}\mathscr D_i$. Moreover, each pair $(\mathscr C_i,\mathscr D_i)$ satisfies the assumptions of \cref{setup:CD}.
\end{thm}
\begin{proof}
	We argue by induction on $n$. The case $n=1$ is trivial. Let $n=2$. Semiorthogonal decompositions with two components are the same as stable $t$-structures, and the bijection of \cref{thm:tstr}(1) preserves stable $t$-structures, so the first claim follows. In particular $\mathscr D_i=\Filt\iota\mathscr C_i$, which gives (A2) for $(\mathscr C_i,\mathscr D_i)$, and (A1) is inherited from $\mathscr D$.

	Let $n\ge3$. A semiorthogonal decomposition $\T=\T_1\perp\cdots\perp\T_n$ is the same as a decomposition $\T=\T_1\perp\T'$ together with a decomposition $\T'=\T_2\perp\cdots\perp\T_n$. So the claim follows from the case $n=2$ for $(\mathscr C,\mathscr D)$ and the induction hypothesis for the resulting pairs $(\mathscr C',\mathscr D')$.
\end{proof}

\section{Stability conditions under derived base change}\label{sec:stab}

We keep \cref{setup:CD}, fix a surjective homomorphism $v\colon K_0(\mathscr D)\to\Lambda$ onto a free abelian group of finite rank, and consider stability conditions on $\mathscr C$ with respect to $v\circ K_0(\iota)$, which is surjective by (A2). In this section we prove the following.

\begin{thm}\label{thm:stab}
	There is an isometric biholomorphism
	\[
		\elementmap{\Stab_\Lambda(\mathscr C)}{\sim}{\Stab_\Lambda(\mathscr D)}{(Z,\mathcal P_{\mathscr C})}{(Z,\mathcal P_{\mathscr D})}
	\]
	given by $\mathcal P_{\mathscr D}(\phi)=\Filt\iota\mathcal P_{\mathscr C}(\phi)$, whose inverse is given by $\mathcal P_{\mathscr C}(\phi)=\iota^{-1}\mathcal P_{\mathscr D}(\phi)$.
\end{thm}

\begin{rmk}\label{rmk:K0}
	If $\mathscr D$ admits a bounded $t$-structure, which is the case whenever $\Stab_\Lambda(\mathscr D)\neq\emptyset$, then $K_0(\iota)\colon K_0(\mathscr C)\to K_0(\mathscr D)$ is an isomorphism by \cref{thm:tstr}(2) and Quillen's d\'evissage theorem \cite[Section~5, Theorem~4]{Qui73} applied to the hearts. In particular, $\Stab(\mathscr C)\cong\Stab(\mathscr D)$ if $K_0(\mathscr D)$ is free of finite rank.
\end{rmk}

\begin{lem}\label{lem:stab-welldef}
	For $\sigma_{\mathscr C}=(Z,\mathcal P_{\mathscr C})\in\Stab_\Lambda(\mathscr C)$, put $\mathcal P_{\mathscr D}(\phi)=\Filt\iota\mathcal P_{\mathscr C}(\phi)$. Then $(Z,\mathcal P_{\mathscr D})\in\Stab_\Lambda(\mathscr D)$.
\end{lem}
\begin{proof}
	The Hom-vanishing is a direct consequence of \cref{prop:hom}, and the support property is clear. We show that every $0\neq M\in\mathscr D$ has an HN filtration.

	By (A2), we have $M\in\iota E_1\ast\cdots\ast\iota E_n$ for some $\sigma_{\mathscr C}$-semistable objects $E_i$. Let $\phi_i$ be the phase of $E_i$. If $\sum_i|Z(E_i)|$ is bounded, then only finitely many classes $v(\iota E_i)$ occur by the support property. So we may choose such a presentation with $\sum_i|Z(E_i)|$ minimal.

	Assume that $\phi_i<\phi_{i+1}$ for some $i$. By \cref{prop:hom}, every object of $\iota E_i\ast\iota E_{i+1}$ is of the form $\iota N$ for an extension $E_i\to N\to E_{i+1}\to\Sigma E_i$ in $\mathscr C$, so we may replace $E_i,E_{i+1}$ by the HN factors of $N$, whose phases lie in $[\phi_i,\phi_{i+1}]$. By the triangle inequality for masses (\cref{sec:stab-prelim}) and the minimality, we have
	\[
		m_{\sigma_{\mathscr C}}(N)=|Z(E_i)|+|Z(E_{i+1})|.
	\]
	Then $N$ is not semistable of phase $\phi_i$. Indeed, otherwise $|Z(E_i)+Z(E_{i+1})|=|Z(N)|=|Z(E_i)|+|Z(E_{i+1})|$, so $\phi_{i+1}-\phi_i\in2\ZZ$, and in particular $\phi_{i+1}\ge\phi_i+2$. But then $\Hom(E_{i+1},\Sigma E_i)=0$ and $N\cong E_i\oplus E_{i+1}$, a contradiction. Hence the first HN factor of $N$ has phase larger than $\phi_i$, and the sequence $(\phi_1,\ldots,\phi_n)$ becomes larger in the lexicographic order.

	Such a replacement does not change $\sum_i|Z(E_i)|$, and the phases stay between the minimum and the maximum of the original ones. Hence only finitely many sequences can occur, and after finitely many replacements we have $\phi_1\ge\cdots\ge\phi_n$. This gives an HN filtration of $M$.
\end{proof}

\begin{proof}[Proof of \cref{thm:stab}]
	The map is well defined by \cref{lem:stab-welldef}. We show that the inverse map is well defined. Let $\sigma_{\mathscr D}=(Z,\mathcal P_{\mathscr D})\in\Stab_\Lambda(\mathscr D)$ with heart $\H_{\mathscr D}$, and let $\H_{\mathscr C}=\iota^{-1}\H_{\mathscr D}$ be the corresponding heart (\cref{thm:tstr}). Since $\iota\H_{\mathscr C}$ is closed under subobjects and quotients in $\H_{\mathscr D}$, the HN filtrations in $\H_{\mathscr D}$ of objects of $\iota\H_{\mathscr C}$ lie in $\iota\H_{\mathscr C}$. Hence $(\H_{\mathscr C},Z)$ defines a stability condition on $\mathscr C$ with slicing $\iota^{-1}\mathcal P_{\mathscr D}$ by \cref{fct:heart-stab}.

	We have $\mathcal P_{\mathscr C}(\phi)\subseteq\iota^{-1}(\Filt\iota\mathcal P_{\mathscr C}(\phi))$ and $\Filt\iota(\iota^{-1}\mathcal P_{\mathscr D}(\phi))\subseteq\mathcal P_{\mathscr D}(\phi)$ for all $\phi$. Since two slicings coincide if one is contained in the other, by the uniqueness of HN filtrations, the two maps are mutually inverse.

	To show that the map is isometric, let $\sigma_{\mathscr C},\tau_{\mathscr C}\in\Stab_\Lambda(\mathscr C)$ correspond to $\sigma_{\mathscr D},\tau_{\mathscr D}$, and put $d=d(\sigma_{\mathscr C},\tau_{\mathscr C})$. By construction, $\iota$ sends HN filtrations to HN filtrations, and hence $d\le d(\sigma_{\mathscr D},\tau_{\mathscr D})$. For the converse inequality, we may assume $d<\infty$. Let $M$ be a $\tau_{\mathscr D}$-semistable object of phase $\phi$. Then $M\in\iota E_1\ast\cdots\ast\iota E_n$ for some $\tau_{\mathscr C}$-semistable $E_j$ of phase $\phi$. The triangle inequality for masses gives
	\[
		m_{\sigma_{\mathscr D}}(M)\le\sum_jm_{\sigma_{\mathscr C}}(E_j)\le e^d\sum_jm_{\tau_{\mathscr C}}(E_j)=e^dm_{\tau_{\mathscr D}}(M).
	\]
	Moreover, $M\in\mathcal P_{\sigma_{\mathscr D}}([\phi-d,\phi+d])$, since the phases of the $\sigma_{\mathscr C}$-HN factors of the $E_j$ lie in $[\phi-d,\phi+d]$. Applying this to the $\tau_{\mathscr D}$-HN factors of an arbitrary object and exchanging $\sigma$ and $\tau$, we obtain $d(\sigma_{\mathscr D},\tau_{\mathscr D})\le d$. Finally, since the map commutes with the local homeomorphisms $\Stab_\Lambda(-)\to\Hom_{\ZZ}(\Lambda,\CC)$ of \cref{fct:deformation}, it is biholomorphic.
\end{proof}

\section{Examples}\label{sec:examples}

Throughout this section, $R$ is a commutative noetherian ring and $I\subseteq J$ are ideals of $R$. We apply the results of \cref{sec:tstr,sec:stab} to the derived base change along $R\to R/I$ and to categories supported on $V(J)$.

\subsection{Noetherian algebras and schemes}\label{sec:noetherian}

Let $A$ be a right noetherian $R$-algebra, that is, a ring $A$ with a ring homomorphism $R\to Z(A)$ such that $A$ is right noetherian. Let $\operatorname{mod}A$ be the category of finitely generated $A$-modules, and let $\D^{\mathrm b}_{V(J)}(\operatorname{mod}A)$ be the full subcategory of $\D^{\mathrm b}(\operatorname{mod}A)\subseteq\D(A)$ consisting of the complexes whose cohomology modules are supported on $V(J)$ as $R$-modules. Since these modules are finitely generated over $A$, this means that they are annihilated by a power of $J$. If $(R,\m)$ is local, $J=\m$ and $A$ is module-finite over $R$, then $\D^{\mathrm b}_{V(J)}(\operatorname{mod}A)$ consists of the complexes with finite-length cohomology, and we write $\D^{\mathrm b}_{\mathrm{fl}}(\operatorname{mod}A)$ for this category.

\begin{prop}\label{prop:ex-algebra}
	The assumptions of \cref{setup:CD} hold for $\mathscr A=A$, $S=R/I$ and $\mathscr D=\D^{\mathrm b}_{V(J)}(\operatorname{mod}A)$. If moreover $\operatorname{Tor}^R_{>0}(A,R/I)=0$, then $A\otimes^{\LL}_RR/I\simeq A/IA$ and
	\[
		\mathscr C=\D^{\mathrm b}_{V(J)}(\operatorname{mod}A/IA).
	\]
\end{prop}
\begin{proof}
	The standard $t$-structure restricts to a bounded $t$-structure on $\mathscr D$, so by \cref{rmk:A2} it suffices to show $\thick\iota\mathscr C=\mathscr D$. Let $M$ be a module in the heart. Since $M$ is annihilated by a power of $J$, it has a finite filtration with factors $J^kM/J^{k+1}M$. These are annihilated by $J\supseteq I$, and hence lie in $\iota\mathscr C$ by \cref{prop:lift}. The last claim is clear, since a complex of $A/IA$-modules lies in $\D^{\mathrm b}_{V(J)}(\operatorname{mod}A)$ if and only if it lies in $\D^{\mathrm b}_{V(J)}(\operatorname{mod}A/IA)$.
\end{proof}

\begin{rmk}\label{rmk:ex-dg}
	\Cref{prop:ex-algebra} extends to locally finitely generated dg algebras \cite[Definition~2.4]{Fus} with the same proof. Here $R\to S$ is as in \cref{setup:RS}, with $H^0(R)$ noetherian local and $I$ proper, and $A$ is a connective dg $R$-algebra whose cohomology modules are finitely generated over $H^0(R)$. Then the assumptions of \cref{setup:CD} hold for the category $\mathscr D=\D_{\mathrm{fl}}(A)$ of dg modules whose total cohomology has finite length over $H^0(R)$. If $S=k$ is the residue field of $H^0(R)$, then $\mathscr C=\D_{\mathrm{fl}}(A\otimes^{\LL}_Rk)$, and \cref{thm:stab} extends Enomoto's isomorphism \cite[Theorem~5.5]{Eno26} from algebraic stability conditions to all stability conditions, without assuming that $H^0(R)$ is complete.
\end{rmk}

The same argument applies to schemes. Let $f\colon X\to\operatorname{Spec}R$ be a morphism from a separated noetherian scheme, and put $Z=f^{-1}(V(J))$ and $X_I=X\times_{\operatorname{Spec}R}\operatorname{Spec}R/I$. We write $\D_{\mathrm{qc}}(X)$ for the derived category of $\mathcal O_X$-modules with quasi-coherent cohomology, and $\D^{\mathrm b}_{\mathrm{coh},Z}(X)$ for its full subcategory of objects with bounded coherent cohomology supported on $Z$. Let $\mathscr A=\operatorname{Perf}_{\mathrm{dg}}(X)$ be the dg enhancement of the perfect complexes on $X$, a small dg $R$-category. Since $\D_{\mathrm{qc}}(X)$ is compactly generated by perfect complexes \cite{BvdB03}, we have $\D_{\mathrm{qc}}(X)\simeq\D(\mathscr A)$. Then $\D(\mathscr A\otimes^{\LL}_RR/I)$ is the derived category of quasi-coherent sheaves on the derived fiber product $X\times^{\mathbf h}_{\operatorname{Spec}R}\operatorname{Spec}R/I$ \cite[Proposition~3.19 and Theorem~4.7]{BFN10}. If $X$ and $\operatorname{Spec}R/I$ are Tor-independent over $R$, the derived fiber product is $X_I$, and $\iota\colon\D_{\mathrm{qc}}(X_I)\to\D_{\mathrm{qc}}(X)$ is the pushforward along $X_I\hookrightarrow X$.

\begin{prop}\label{prop:ex-scheme}
	The assumptions of \cref{setup:CD} hold for $\mathscr A=\operatorname{Perf}_{\mathrm{dg}}(X)$, $S=R/I$ and $\mathscr D=\D^{\mathrm b}_{\mathrm{coh},Z}(X)$. If moreover $X$ and $\operatorname{Spec}R/I$ are Tor-independent over $R$, then
	\[
		\mathscr C=\D^{\mathrm b}_{\mathrm{coh},Z}(X_I).
	\]
\end{prop}
\begin{proof}
	The proof is the same as that of \cref{prop:ex-algebra}, using the filtration of a coherent sheaf $\mathcal F$ supported on $Z$ with factors $J^k\mathcal F/J^{k+1}\mathcal F$.
\end{proof}

\subsection{Partial crepant resolutions of type \texorpdfstring{$A$}{A}}\label{sec:typeA}

Let $k$ be an algebraically closed field of characteristic zero. By a singularity we mean a complete local normal Gorenstein $k$-algebra $(R,\m)$ with residue field $k$. A \emph{partial crepant resolution} of $(R,\m)$ is a projective birational morphism $\pi\colon Y\to\operatorname{Spec}R$ such that $Y$ is normal and $\omega_Y\cong\pi^*\omega_R$, and we write $\D^{\mathrm b}_{\mathrm{coh},0}(Y)=\D^{\mathrm b}_{\mathrm{coh},\pi^{-1}(\m)}(Y)$. A \emph{$cA_n$ singularity} is a three-dimensional singularity $(R,\m)$ such that $R/(g)$ is an $A_n$ surface singularity for a general $g\in\m$. For $m\ge1$, let $X_m$ be the minimal resolution of the $A_m$ surface singularity.

\begin{thm}\label{thm:typeA}
	Let $Y\to\operatorname{Spec}R$ be a partial crepant resolution of an $A_n$ surface singularity or of a $cA_n$ singularity, whose fiber over the closed point is one-dimensional with $m$ irreducible components. Then the $t$-structures, bounded $t$-structures, algebraic $t$-structures, semiorthogonal decompositions and simple-minded collections of $\D^{\mathrm b}_{\mathrm{coh},0}(Y)$ correspond bijectively to those of $\D^{\mathrm b}_{\mathrm{coh},0}(X_m)$, and there is an isometric biholomorphism
	\[
		\Stab\bigl(\D^{\mathrm b}_{\mathrm{coh},0}(Y)\bigr)\cong\Stab\bigl(\D^{\mathrm b}_{\mathrm{coh},0}(X_m)\bigr).
	\]
	In particular, if $k=\CC$, then $\Stab(\D^{\mathrm b}_{\mathrm{coh},0}(Y))$ is connected and simply connected.
\end{thm}

The proof consists of two reductions, each of which divides out a regular element by means of the results of \cref{sec:noetherian}.

\runin{From $cA_n$ to $A_n$} Let $R$ be a $cA_n$ singularity and $\pi\colon Y\to\operatorname{Spec}R$ a partial crepant resolution. By Reid's general elephant theorem \cite{Rei83} (see \cite[Section~2.3]{Wem23} for this form), for a general $g\in\m$ the fiber $Y_g=Y\times_{\operatorname{Spec}R}\operatorname{Spec}R/(g)$ is a partial crepant resolution of the $A_n$ surface singularity $R/(g)$, with the same fiber over the closed point. Since $g$ is a non-zero-divisor on $R$ and on $\mathcal O_Y$, the scheme $Y$ and $\operatorname{Spec}R/(g)$ are Tor-independent over $R$, so \cref{prop:ex-scheme} with $I=(g)$ and $J=\m$ applies to $\D^{\mathrm b}_{\mathrm{coh},0}(Y_g)\to\D^{\mathrm b}_{\mathrm{coh},0}(Y)$. Alternatively, one can argue with modifying algebras, after controlling $\operatorname{Ext}^1$ as in \cite{IW18}.

\runin{From $A_n$ to gentle orders} Let $G=\mu_{n+1}$ act on $k[[x,y]]$ by $\zeta\cdot(x,y)=(\zeta x,\zeta^{-1}y)$, so that $R=k[[x,y]]^G$ is the $A_n$ surface singularity, and let $\Pi=k[[x,y]]\ast G$ be the skew group algebra, which is isomorphic to $\End_R(k[[x,y]])$ \cite{Aus86}. Then $\Pi$ is the completed path algebra of the quiver $Q_n$
\[
	\begin{tikzpicture}[baseline=(c.base),>={Stealth[length=4pt]}]
		\coordinate (c) at (0,0);
		\def\R{1.6}
		\foreach \ang/\lab in {90/0,30/1,-30/2,-150/{n-1},150/n}{\node at (\ang:\R) {$\lab$};}
		\node at (-90:\R) {$\cdots$};
		\foreach \s in {150,90,30,-30,-90,-150}{
			\pgfmathsetmacro{\e}{\s-60}
			\draw[->] (\s-12:\R+0.18) arc[start angle=\s-12,end angle=\e+12,radius=\R+0.18];
			\draw[->] (\e+12:\R-0.18) arc[start angle=\e+12,end angle=\s-12,radius=\R-0.18];
		}
		\node at (60:\R+0.5) {\scriptsize$a_0$};
		\node at (60:\R-0.5) {\scriptsize$b_0$};
		\node at (120:\R+0.5) {\scriptsize$a_n$};
		\node at (120:\R-0.5) {\scriptsize$b_n$};
		\node at (0:\R+0.5) {\scriptsize$a_1$};
		\node at (0:\R-0.5) {\scriptsize$b_1$};
		\node at (180:\R+0.62) {\scriptsize$a_{n-1}$};
		\node at (180:\R-0.62) {\scriptsize$b_{n-1}$};
	\end{tikzpicture}
\]
with arrows $a_i\colon i\to i+1$ (multiplication by $x$) and $b_i\colon i+1\to i$ (multiplication by $y$) for $i\in\ZZ/(n+1)$, modulo the commutativity relations $ab=ba$ at each vertex. The element $t=xy\in R$ is central in $\Pi$ and a non-zero-divisor on $R$ and on $\Pi$, and
\[
	\Gamma_n=\Pi/t\Pi=\widehat{kQ_n}/(ab,\ ba)
\]
is a gentle order in the sense of \cite{Gne25}, in which all paths of length two consisting of one $a$ and one $b$ vanish.

The partial crepant resolutions $Y_E\to\operatorname{Spec}R$ correspond to the subsets $E\subseteq\ZZ/(n+1)$ containing $0$, where the elements of $E\setminus\{0\}$ correspond to the exceptional curves of $Y_E$. In particular, $|E|=m+1$ in the situation of \cref{thm:typeA}. Put $e_E=\sum_{i\in E}e_i$ and $\Pi_E=e_E\Pi e_E$. By \cite{VdB04} and \cite[Theorem~4.6]{IKWY15}, there is an $R$-linear equivalence $\D^{\mathrm b}(\operatorname{coh}Y_E)\simeq\D^{\mathrm b}(\operatorname{mod}\Pi_E)$, which restricts to $\D^{\mathrm b}_{\mathrm{coh},0}(Y_E)\simeq\D^{\mathrm b}_{\mathrm{fl}}(\operatorname{mod}\Pi_E)$.

Since $t$ is a central non-zero-divisor on $R$ and on $\Pi_E$, \cref{prop:ex-algebra} with $I=(t)$ and $J=\m$ applies to $\Pi_E$, and
\[
	\Pi_E/t\Pi_E=e_E\Gamma_ne_E.
\]
The nonzero paths of $\Gamma_n$ are those consisting only of $a$'s or only of $b$'s. Hence every nonzero path of positive length in $e_E\Gamma_ne_E$ factors uniquely into paths $a\cdots a$, or into paths $b\cdots b$, between cyclically consecutive elements of $E$. Therefore
\[
	e_E\Gamma_ne_E\cong\Gamma_{|E|-1},
\]
which depends only on $|E|$.

The minimal resolution $X_m$ is the case $n=m$ and $E=\ZZ/(m+1)$. Hence the two reductions relate both $\D^{\mathrm b}_{\mathrm{coh},0}(Y)$ and $\D^{\mathrm b}_{\mathrm{coh},0}(X_m)$ to $\D^{\mathrm b}_{\mathrm{fl}}(\operatorname{mod}\Gamma_m)$, whose Grothendieck group is free with basis the $m+1$ classes of simple modules. The correspondences in \cref{thm:typeA} now follow from \cref{thm:tstr,thm:SMC,thm:SOD,thm:stab} and \cref{rmk:K0}. The last claim follows from \cite{IUU10}, as explained in the following remark.

\begin{rmk}\label{rmk:IUU-support}
	Let $k=\CC$, and let $X$ be the minimal resolution of the algebraic surface $\CC^2/\mu_{m+1}$. Ishii, Ueda and Uehara showed that the space of locally finite stability conditions on the derived category $\D^{\mathrm b}_{\mathrm{coh},0}(X)$ of coherent sheaves supported on the exceptional fiber is connected and simply connected \cite{IUU10}. This space contains stability conditions whose heart is algebraic, and these satisfy the support property. The locally finite stability conditions with the support property form a union of connected components \cite[Theorem~1.2]{Bri}, \cite[Proposition~B.4]{BM11}, so the whole space coincides with $\Stab(\D^{\mathrm b}_{\mathrm{coh},0}(X))$.

	The scheme $X_m$ is the base change of $X$ to the completion of $\CC^2/\mu_{m+1}$ at the singular point, so $X$ and $X_m$ have the same derived fiber over this point. We apply \cref{prop:ex-scheme} with $I=J=\m$ to both. In both cases, $\mathscr C$ consists of the objects on the derived fiber with bounded coherent cohomology. Hence \cref{thm:stab} and \cref{rmk:K0} give
	\[
		\Stab\bigl(\D^{\mathrm b}_{\mathrm{coh},0}(X)\bigr)\cong\Stab\bigl(\D^{\mathrm b}_{\mathrm{coh},0}(X_m)\bigr).
	\]
	This proves the last claim of \cref{thm:typeA}.
\end{rmk}

\begin{rmk}\label{rmk:typeA-previous}
	For a crepant small resolution $Y$ of an isolated $cA_n$ singularity whose general hyperplane section is the minimal resolution of the $A_n$ surface singularity, the first reduction in the proof was obtained by Toda \cite[Theorem~7.2]{Toda-CY}, using his localization theorem \cite[Section~5]{Toda-CY}. For general $3$-fold flops, a connected component of normalized stability conditions on $\D^{\mathrm b}_{\mathrm{coh},0}(Y)$ was described by Hirano and Wemyss \cite{HW23}, extending \cite{Tod08}.
\end{rmk}

\begin{rmk}\label{rmk:IUU}
	The silting theory of the gentle order $\Gamma_m$ can be developed as for gentle algebras, whose silting objects are described by graded admissible dissections of a marked surface \cite{APS19}. Combined with \cite{Bri09Kl} and \cref{thm:typeA}, this gives another approach to the result of \cite{IUU10}. We do not pursue this here.
\end{rmk}

\bibliographystyle{alpha}
\bibliography{references}

\end{document}